\documentclass[11pt,a4paper]{article}
\usepackage[T1]{fontenc}
\usepackage[utf8]{inputenc}
\usepackage{lmodern}
\usepackage[margin=2.8cm]{geometry}
\usepackage{amsmath,amssymb,amsthm}
\usepackage{enumitem}
\usepackage{xcolor}

\newif\ifmark   \markfalse
\newif\ifthesis \thesisfalse
\ifdefined\ThesisText \thesistrue \markfalse \fi
\ifdefined\CleanText  \markfalse \fi
\newcommand{\fix}[3]{\ifthesis #2\else\ifmark{\color{blue}#3}\fixno{#1}\else #3\fi\fi}
\newcommand{\fixno}[1]{\ifmmode^{\color{blue}[#1]}\else\textsuperscript{\color{blue}[#1]}\fi}

\newtheorem*{theorem}{Theorem}
\newtheorem*{lemma}{Lemma}
\DeclareMathOperator{\supp}{supp}
\DeclareMathOperator{\conv}{conv}
\newcommand{\R}{\mathbb{R}}
\newcommand{\cU}{\mathcal{U}}
\newcommand{\cB}{\mathcal{B}}
\newcommand{\pt}{\tilde p}
\newcommand{\ip}[2]{\langle #1,#2\rangle}
\newcommand{\einf}{e_\infty}

\title{A Banach space with a Lipschitz Gateaux-smooth bump\\ has $w^*$-fragmentable dual}
\author{Mogens Fosgerau\thanks{This is the third paper of the author's Ph.D.\ thesis, \emph{Three papers in analysis and general topology}, Department of Mathematics, University College London, 1992\ifthesis\else, with corrections\fi.}}
\date{}

\begin{document}
\maketitle

\section*{Introduction}

In \cite{NPP} Namioka, Phelps and Preiss proved a theorem which stated that a Banach-space with a Gateaux-smooth norm is weak Asplund. Later, in \cite{Rib2}, Ribarska showed that the idea of the proof in \cite{NPP} could be used to obtain a stronger theorem, namely that the existence of a Gateaux-smooth norm implies that the dual is $w^*$-fragmentable. The $w^*$-fragmentability of the dual implies the weak Asplund property (see \cite{CK}). Then in \cite{DGZ} Deville remarked that the Namioka-Phelps-Preiss theorem still holds with the strictly weaker (see \cite{Hay1} and \cite{Hay2}) assumption of existence of a Lipschitz Gateaux-differentiable bump.

The aim of this paper is to use the technique of the Namioka-Phelps-Preiss theorem to prove that the existence of a Lipschitz Gateaux-differentiable bump implies that the dual is $w^*$-fragmentable. In fact, we shall assume a slightly weaker condition; let us state the theorem.

\begin{theorem}
Let $(E,\|\cdot\|)$ be a Banach-space such that there exists a Lipschitz bump-function, $\phi:E\to\R$, satisfying
\[
\liminf_{t\to0^+} t^{-1}[\,\phi(x+tu)+\phi(x-tu)-2\phi(x)\,]\ge 0,
\]
for all $x,u$.

Then $(E^*,w^*)$ is fragmentable.
\end{theorem}

Before we proceed with the proof we shall state the necessary definitions and theorems. For further background the reader is referred to \cite{Phe}.

A bump-function is a real-valued function assuming only non-negative values and with bounded, non-empty support. One should note that we do not need the positivity assumption, since, if we have a bump which assumes both negative and positive values, we can take the positive part.

If $X$ is a topological space and $\rho$ is a metric on it we say that $\rho$ fragments $X$ if, for every $\epsilon>0$ and for every non-empty subset $Y$ of $X$, there exists a non-empty relatively open subset $U$ of $Y$ whose $\rho$-diameter is at most $\epsilon$. A topological space is said to be fragmentable if there exists a fragmenting metric on it.

A Banach space $E$ is called weak Asplund if every \fix{1}{convex}{continuous convex} function on $E$ is Gateaux-differentiable at a dense $G_\delta$-subset of its domain. In \cite{CK} we find the following theorem: If $(E^*,w^*)$ is fragmentable then $E$ is weak Asplund.

A well-ordered family $\cU=\{\,U_\xi:\fix{2}{0<\xi<\xi_0}{0\le\xi<\xi_0}\,\}$ of subsets of the topological space $X$ is said to be a relatively open partitioning of $X$ if $U_0=\emptyset$, $U_\xi$ is a relatively open subset of $X\setminus(\bigcup_{\eta<\xi}U_\eta)$ for every $\xi$, $0<\xi<\xi_0$ and $X=\bigcup\cU$.

A family $\cU$ is said to be a $\sigma$-relatively open partitioning of $X$ if $\cU=\bigcup_n\cU^n$, where $\cU^n$, $n=1,2,\ldots$ are relatively open partitionings of $X$ and $\cU$ is a separating $\sigma$-relatively open partitioning of $X$ if $\cU$ separates points. By \cite{Rib1}, Theorem 1.9 a topological space is fragmentable if and only if it admits a separating $\sigma$-relatively open partitioning.

To ease notation we shall define
\[
\Delta f(x,u)=f(x+u)+f(x-u)-2f(x)
\]
for all $f,x$ and $u$.

With all the artillery in position we can attack the proof. Let us begin with a

\begin{lemma}
The following two statements are equivalent.
\begin{enumerate}[label=\textup{(\arabic*)}]
\item There exists a Lipschitz bump-function, $\phi:E\to\R$, satisfying, for all $x,u$,
\[
\liminf_{t\to0^+} t^{-1}[\,\phi(x+tu)+\phi(x-tu)-2\phi(x)\,]\ge 0.
\]
\item There exists a function $p_0:E\to\R$ having the following properties:
\begin{enumerate}[label=\textup{(\roman*)}]
\item $p_0(x)\ge 0$;
\item $p_0(\lambda x)=|\lambda|p_0(x)$;
\item $\exists\,c,C$ such that $B(0,c)\subset\{\,x:p_0(x)\le1\,\}\subset B(0,C)$;
\item $p_0$ is Lipschitz; and
\item $\forall x,u\in E\fix{3}{}{,\ x\ne0:}\quad \displaystyle\limsup_{t\to0^+} t^{-1}[\,p_0(x+tu)+p_0(x-tu)-2p_0(x)\,]\le0$.
\end{enumerate}
\end{enumerate}
\end{lemma}

\begin{proof}[Proof of lemma]
The implication $(2)\Rightarrow(1)$ follows immediately upon defining
\[
\phi(x)=(\,1-p_0^2(x)\,)^+ .
\]
\fix{3}{}{(At $x=0$, where (v) is not available, note that $\Delta p_0^2(0,tu)=2t^2p_0^2(u)$.)}

So let us assume that $\phi$ is a bump with $\emptyset\ne\supp\phi\subset B(0,C)$ and \fix{4}{$0\in\supp\phi$}{$\phi(0)>0$}, Lipschitz-constant $K$, satisfying
\[
\liminf_{t\to0^+}t^{-1}\Delta\phi(x,tu)\ge0,
\]
for all $x,u$. Following Leduc \cite{Led} we define
\[
h(x)=\int\phi(tx)\,dt\quad\text{and}\quad p_0(x)=h(x)^{-1}.
\]
Now conditions (i), (ii) and (iii) are trivially satisfied. We shall prove (iv) and (v).

First note that we have \fix{5}{$|x|/c\le p_0(x)\le|x|/C$}{$|x|/C\le p_0(x)\le|x|/c$} for all $x$. Given $x$ and $y$ we can assume that $0\ne|x|\le|y|$. If $c|y|\le C|x|$ then
\begin{align*}
|\,p_0(x)-p_0(y)\,|&=|x|\,|\,p_0(x/|x|)-p_0(y/|x|)\,|\\
&\le|x|\,p_0\Bigl(\frac{x}{|x|}\Bigr)p_0\Bigl(\frac{y}{|x|}\Bigr)\,2\int_0^C\Bigl|\,\phi\Bigl(t\frac{x}{|x|}\Bigr)-\phi\Bigl(t\frac{y}{|x|}\Bigr)\Bigr|\,dt\\
&\le|x|\,\frac1{c^2}\,\frac{|y|}{|x|}\,K\,\Bigl|\frac{x}{|x|}-\frac{y}{|x|}\Bigr|\,C^2\\
&\le\frac{C^3}{c^3}K\,|x-y|.
\end{align*}
In case $c|y|\ge C|x|$ we have
\begin{align*}
0\le p_0(y)-p_0(x)&\le|y|/c-|x|/C\le|y-x|/c+|x|/c-|x|/C\\
&\le|y-x|/c+(|y|-|x|)/C\le(1/c+1/C)|y-x|.
\end{align*}
This proves (iv). To prove (v) note that since $\phi$ is Lipschitz we get by Fatou's lemma that\fix{3}{}{, for $x\ne0$,}
\[
\limsup t^{-1}\bigl[2h(x)-h(x+tu)-h(x-tu)\bigr]\le0.
\]
The differentiability assertion now follows by the chainrule.
\end{proof}

\begin{proof}[Proof of theorem]
First apply the lemma to yield a function $p_0$ satisfying (i) to (v). For the sake of easy reference the conditions (i) to (iv) of the lemma will be called condition $(\alpha)$. Note that (v) is not part of condition $(\alpha)$.

Let $B^*$ be the dual unit ball. Since $E^*=\bigcup_m mB^*$ it suffices to show that $B^*$ is a fragmentable space in the weak star topology. To do this it suffices to produce a separating $\sigma$-relatively open partitioning of $(B^*,w^*)$.

Given a function $p$ satisfying condition $(\alpha)$ we let $\pt$ be the norm, equivalent to the original norm, having unit ball $\overline{\conv}\{\,x:p(x)\le1\,\}$. Note that $\pt\le p$.

\medskip
We shall use the following basic construction. Let $U$ be contained in $B^*$ and let $p$ satisfy condition $(\alpha)$. Given $\epsilon$ and $\beta$ we construct a relatively open partitioning
\[
\cB=\{\,V_\xi:0\le\xi<\xi_0\,\}
\]
of $(U,w^*)$ and associate to every element $V_\xi$ of $\cB$ a non-negative real $s_\xi$, an element $e_\xi\in E$ with $p(e_\xi)=1$ and a new function $p_\xi$, satisfying condition $(\alpha)$, in the following way.

Let $V_0=\emptyset$, $s_0=0$ and $e_0,p_0$ be arbitrary. Assume we have constructed $V_\eta$, $s_\eta$, $e_\eta$ and $p_\eta$ for all $\eta<\xi$ and consider $R_\xi=U\setminus(\bigcup_{\eta<\xi}V_\eta)$.

If $R_\xi=\emptyset$ we put $\xi_0=\xi$ and stop the process.

If not, we put
\[
s_\xi=\sup\{\,\ip{x^*}{x}:x^*\in R_\xi,\ p(x)\le1\,\}.
\]

If $s_\xi=0$ it means that $R_\xi=\{0\}$, by condition $(\alpha)$. Then put $V_\xi=\{0\}$, $\xi_0=\xi+1$, let $e_\xi$ and $p_\xi$ be arbitrary and stop.

If $s_\xi>0$ then there exists $e_\xi\in E$ with $p(e_\xi)=1$ such that
\[
V_\xi=\{\,x^*\in R_\xi:\ip{x^*}{e_\xi}>(1-\epsilon)s_\xi\,\}\ne\emptyset.
\]
Moreover, $V_\xi$ is $w^*$-relatively open in $R_\xi$. We put
\[
q_\xi(x)=\inf\{\,p_0(x-\lambda e_\xi):\lambda\in\R\,\},
\]
for all $x\in E$, and
\[
p_\xi^2=p^2+\beta^2q_\xi^2.
\]
Note that $p_\xi$ satisfies condition $(\alpha)$ and that the process stops.

Thus the relatively open partitioning $\cB$ of $U$ is constructed.

\medskip
We shall now construct the $\sigma$-relatively open partitioning $\cU=\bigcup_n\cU^n$ of $(B^*,w^*)$. Fix two sequences of positive real numbers $\frac14>\epsilon_1>\epsilon_2>\ldots$ and $\beta_1>\beta_2>\ldots$ such that
\[
\sum\beta_k^2<3,\quad\sum\frac{\sqrt{\epsilon_k}}{\beta_k}<\infty\quad\text{and}\quad\sum\epsilon_k<\infty.
\]
Applying the basic construction with $U=B^*$, $p=p_0$, $\epsilon=\epsilon_1$ and $\beta=\beta_1$ we obtain a relatively open partitioning $\cU^1=\{\,U^1_\xi:0\le\xi<\xi_1\,\}$ of $(B^*,w^*)$ and for all $\xi<\xi_1$ we get $s^1_\xi\ge0$, $e^1_\xi\in E$ and $p^1_\xi$ satisfying condition $(\alpha)$ with $p^1_\xi(e^1_\xi)=1$.

If we have constructed relatively open partitionings $\cU^1,\cU^2,\ldots,\cU^n$ we consider $U^n_\xi\in\cU^n=\{\,U^n_\xi:0\le\xi<\xi_n\,\}$, and apply the basic construction to $U=U^n_\xi$ with $p=p^n_\xi$, $\epsilon=\epsilon_{n+1}$ and $\beta=\beta_{n+1}$.

We then get a relatively open partitioning $\cU^n_\xi=\{\,U^n_{\xi\eta}:0\le\eta<\eta^n_\xi\,\}$ of $U^n_\xi$ to every element of which a function $p^n_{\xi\eta}$ satisfying condition $(\alpha)$ and a point $e^n_{\xi\eta}$ with $p^n_{\xi\eta}(e^n_{\xi\eta})=1$ are associated.

Now $\cU^{n+1}=\bigcup\{\,\cU^n_\xi:0\le\xi<\xi_n\,\}$ is a relatively open partitioning of $B^*$ if its elements $U^n_{\xi\eta}$ are ordered alphabetically (see \cite{Rib1}, prop.\ 1.5) and $\cU^{n+1}$ is a refinement of $\cU^n$.

\medskip
We shall now see that $\cU$ is separating.

Let us assume the contrary, i.e.\ there exist two points $x_1^*,x_2^*\in B^*$ such that they belong to the same element $V_n$ of $\cU^n$ for all $n$. Let $s_n$, $p_n$ and $e_n$ be the associated reals, functions and points, respectively, from the construction. By assumption $s_n>0$ for all $n$. \fix{6}{}{Let $R_n$ be the remainder set from which $V_n$ was cut in the basic construction, so that $V_n\subset R_n\subset V_{n-1}$.}

The construction immediately gives us that the following properties hold:
\begin{enumerate}[label=\textup{(\roman*)}]
\item $B^*=V_0\supset V_1\supset V_2\supset\ldots\supset\bigcap V_n\supset\{x_1^*,x_2^*\}$;
\item $s_n=\sup\{\,\ip{x^*}{x}:x^*\in\fix{6}{V_n}{R_n},\ p_{n-1}(x)\le1\,\}>0$;
\item $V_n\subset\{\,x^*\in V_{n-1}:\ip{x^*}{e_n}>(1-\epsilon_n)s_n\,\}$ for all $n$;
\item $p_{n-1}(e_n)=1$ for all $n$; and
\item $p_n^2=p_{n-1}^2+\beta_n^2q_n^2$, where $q_n(x)=\inf\{\,p_0(x-\lambda e_n):\lambda\in\R\,\}$.
\end{enumerate}

We will derive the following facts.

\begin{enumerate}[label=\textup{(\alph*)},leftmargin=*]
\item $\{p_n\}$ is an increasing sequence of functions, all satisfying condition $(\alpha)$, converging uniformly on bounded sets to a function $p_\infty$ satisfying condition $(\alpha)$ and $p_0\le p_\infty\le2p_0$.

To see this note that
\[
p_0^2\le p_n^2=p_0^2+\sum_{k=1}^n\beta_k^2q_k^2\le\Bigl(1+\sum_{k=1}^n\beta_k^2\Bigr)p_0^2\le4p_0^2,
\]
so the sequence converges and $p_0\le p_\infty\le2p_0$. Hence, if $\|x\|\le K$, then
\[
p_\infty^2(x)-\sum_1^n\beta_k^2q_k^2(x)-\fix{7}{p_0(x)}{p_0^2(x)}=\sum_{n+1}^\infty\beta_k^2q_k^2(x)\le\sum_{n+1}^\infty\beta_k^2p_0^2(x)\le\sum_{n+1}^\infty\beta_k^2\frac{K^2}{c^2}\to0.
\]
Thus the sequence $p_n^2$ converges uniformly on bounded sets, hence so does $p_n$.

\item $s_n\ge s_{n+1}\to s_\infty\ge0$.

Using $\fix{6}{V_{n+1}\subset V_n}{R_{n+1}\subset R_n}$ and $p_n\ge p_{n-1}$ we have
\begin{align*}
0<s_{n+1}&=\sup\{\,\ip{x^*}{x}:x^*\in\fix{6}{V_{n+1}}{R_{n+1}},\ p_n(x)\le1\,\}\\
&\le\sup\{\,\ip{x^*}{x}:x^*\in\fix{6}{V_n}{R_n},\ p_{n-1}(x)\le1\,\}=s_n.
\end{align*}

\item $e_n\to\einf$ with $p_\infty(\einf)=1$.

To prove this we will show that
\[
\pt_0(e_{n+1}-e_n)\le10\frac{\sqrt{\epsilon_n}}{\beta_n}+4\epsilon_n
\]
for $n$ sufficiently large. The conclusion then follows since $\frac1C\|\cdot\|\le\pt_0$, $\sum\frac{\sqrt{\epsilon_n}}{\beta_n}<\infty$ and $\sum\epsilon_n<\infty$.

Let $n$ be a positive integer. We have $p_{n-1}(e_n)=1$ and $q_n(e_n)=0$ so $p_n(e_n)=1$. Let us estimate $p_{n-1}(e_{n+1})$.
\[
s_np_{n-1}(e_{n+1})\ge\sup\{\,\ip{x_1^*}{x}:p_{n-1}(x)\le1\,\}\,p_{n-1}(e_{n+1})\ge\ip{x_1^*}{e_{n+1}}>(1-\epsilon_{n+1})s_{n+1},
\]
by positive homogeneity. On the other hand
\[
(1-\epsilon_n)s_n<\ip{x_1^*}{e_n}\le\sup\{\,\ip{x_1^*}{x}:p_n(x)\le1\,\}\,p_n(e_n)\le s_{n+1}.
\]
Therefore
\[
p_{n-1}(e_{n+1})>(1-\epsilon_{n+1})\frac{s_{n+1}}{s_n}>(1-\epsilon_{n+1})(1-\epsilon_n)>(1-2\epsilon_n)>0.
\]
We can now estimate
\begin{align*}
q_n^2(e_{n+1})&=\frac{p_n^2(e_{n+1})-p_{n-1}^2(e_{n+1})}{\beta_n^2}=\frac{1-p_{n-1}^2(e_{n+1})}{\beta_n^2}\\
&<\frac{4\epsilon_n(1-\epsilon_n)}{\beta_n^2}<4\frac{\epsilon_n}{\beta_n^2}
\end{align*}
or
\[
q_n(e_{n+1})<2\frac{\sqrt{\epsilon_n}}{\beta_n}.
\]

We can express $e_{n+1}$ as $e_{n+1}=\lambda_ne_n+u_n$, where $\lambda_n\in\R$ and $u_n\in E$ satisfies
\[
p_0(u_n)=q_n(e_{n+1})<2\frac{\sqrt{\epsilon_n}}{\beta_n},
\]
so
\[
p_n(u_n)\le2p_0(u_n)<4\frac{\sqrt{\epsilon_n}}{\beta_n}.
\]

Note that for all $e$ such that $p_n(e)\le1$ we have $\ip{x_1^*}{e}\le s_{n+1}$, so $\ip{x_1^*}{e}\le s_{n+1}$ for all $e$ with $\pt_n(e)\le1$, hence $\pt_n^*(x_1^*)\le s_{n+1}\le s_n$.

We now have
\begin{align*}
|\lambda_n-1|&=\frac{|\ip{x_1^*}{e_{n+1}-u_n-e_n}|}{\ip{x_1^*}{e_n}}\le\frac{|\ip{x_1^*}{e_{n+1}-e_n}|+|\ip{x_1^*}{u_n}|}{\ip{x_1^*}{e_n}}\\
&\le\frac{2\epsilon_ns_n+4\frac{\sqrt{\epsilon_n}}{\beta_n}s_n}{(1-2\epsilon_n)s_n}\le4\epsilon_n+8\frac{\sqrt{\epsilon_n}}{\beta_n}.
\end{align*}
Consequently, using that $\pt_0(e_n)\le p_{n-1}(e_n)=1$, we have
\begin{align*}
\pt_0(e_{n+1}-e_n)=\pt_0(\,(\lambda_n-1)e_n+u_n)&\le|\lambda_n-1|\pt_0(e_n)+\pt_0(u_n)\\
&\le4\epsilon_n+10\frac{\sqrt{\epsilon_n}}{\beta_n}
\end{align*}
so $\{e_n\}$ converges to $\einf$.

The fact that $p_\infty(\einf)=1$ is immediate from $p_n\to p_\infty$ uniformly on bounded sets, $e_n\to\einf$ and $p_{n-1}(e_n)=1$. This establishes (c).
\end{enumerate}

For all $n$ we have $(1-\epsilon_n)s_n<\ip{x_1^*}{e_n}\mathrel{\fix{8}{<}{\le}}\pt_n^*(x_1^*)\pt_n(e_n)\le s_{n+1}$. Letting $n\to\infty$ we observe that $s_\infty=\ip{x_1^*}{\einf}=\ip{x_2^*}{\einf}$. \fix{9}{}{Moreover $s_\infty>0$, since $s_{n+1}>(1-\epsilon_n)s_n$ for all $n$, $s_1>0$ and $\sum\epsilon_n<\infty$.}

Note that $\pt_\infty$ is an equivalent norm with $\pt_\infty\le p_\infty$.

For all $x$ with $p_\infty(x)\le1$ we have $\ip{x_1^*}{x}\le s_n$ for all $n$, so $\ip{x_1^*}{x}\le s_\infty$ whenever $\pt_\infty(x)\le1$. It follows that $\pt_\infty^*(x_1^*)\le s_\infty$.

Now $\pt_\infty(\einf)\le p_\infty(\einf)=1$, so
\begin{gather*}
s_\infty=\ip{x_1^*}{\einf}\le\pt_\infty^*(x_1^*)\le s_\infty,\\
\pt_\infty^*(x_1^*)=s_\infty\quad\text{and}\quad\pt_\infty(\einf)=1.
\end{gather*}

Hence \fix{10}{$x_1^*$ and $x_2^*$}{$s_\infty^{-1}x_1^*$ and $s_\infty^{-1}x_2^*$} belong to the subdifferential of $\pt_\infty$ at $\einf$. We must now show that $\pt_\infty$ is Gateaux-differentiable at $\einf$, since this implies that $x_1^*=x_2^*$, a contradiction.

Let $K$ be the Lipschitz constant of $p_0$, and note that we have
\begin{align*}
\Delta p_0^2(x,tu)&=[\,p_0(x+tu)+p_0(x-tu)\,]\Delta p_0(x,tu)+[\,p_0(x+tu)-p_0(x-tu)\,]^2\\
&\qquad-[\,p_0(x)-p_0(x+tu)\,]^2-[\,p_0(x)-p_0(x-tu)\,]^2\\
&\le[\,p_0(x+tu)+p_0(x-tu)\,]\Delta p_0(x,tu)+4K^2t^2|u|^2.
\end{align*}

Let $\{\gamma_k\}$ be reals such that $q_k(\einf)=p_0(\einf-\gamma_ke_k)$ for all $k$, and note that
\begin{multline*}
q_k^2(\einf+tu)+q_k^2(\einf-tu)-2q_k^2(\einf)\\
\le\fix{11}{p_k^2(\einf-\gamma_ke_k+tu)+p_k^2(\einf-\gamma_ke_k-tu)-2p_k^2(\einf)}{p_0^2(\einf-\gamma_ke_k+tu)+p_0^2(\einf-\gamma_ke_k-tu)-2p_0^2(\einf-\gamma_ke_k)}
\end{multline*}
for all $t$ and $u$.

By convexity we get
\begin{align*}
0&\le\limsup t^{-1}\Delta\pt_\infty^2(\einf,tu)\\
&\le\limsup t^{-1}\Delta p_\infty^2(\einf,tu)\\
&=\limsup t^{-1}\bigl[\,\Delta p_0^2(\einf,tu)+\textstyle\sum\beta_k^2\Delta q_k^2(\einf,tu)\,\bigr]\\
&\le\limsup t^{-1}\bigl[\,\Delta p_0^2(\einf,tu)+\textstyle\sum\beta_k^2\Delta p_0^2(\einf-\gamma_ke_k,tu)\,\bigr]\\
&\le\limsup t^{-1}\Delta p_0^2(\einf,tu)\\
&\quad+\limsup t^{-1}\Bigl(\,\sum_{k<N}\beta_k^2\bigl(\,\fix{12}{[\,p_0^2(\einf-\gamma_ke_k+tu)+p_0^2(\einf-\gamma_ke_k-tu)\,]}{[\,p_0(\einf-\gamma_ke_k+tu)+p_0(\einf-\gamma_ke_k-tu)\,]}\\
&\hspace{16em}\cdot\Delta p_0(\einf-\gamma_ke_k,tu)+4K^2t^2|u|^2\,\bigr)\\
&\qquad+\sum_{k\ge N}\beta_k^2\bigl(\,\fix{12}{[\,p_0^2(\einf-\gamma_ke_k+tu)+p_0^2(\einf-\gamma_ke_k-tu)\,]}{[\,p_0(\einf-\gamma_ke_k+tu)+p_0(\einf-\gamma_ke_k-tu)\,]}2K|u|t+4K^2t^2|u|^2\,\bigr)\Bigr)\\
&\le M\sum_{k\ge N}\beta_k^2,
\end{align*}
for some constant $M$, and this sum converges to $0$ as $N\to\infty$. \fix{3}{}{(If $\einf-\gamma_ke_k=0$ for some $k<N$, then (v) does not apply to that term, but the term is $O(t^2)$ by (ii).)}

Thus we see that $\pt_\infty$ is Gateaux-differentiable at $\einf$; this is the contradiction we sought and the proof is concluded.
\end{proof}

\ifmark
\clearpage
\section*{Corrections to the thesis version}
This list and the blue marks disappear with \verb|\markfalse|. Page numbers are those printed in the thesis.
\begin{enumerate}[label={[\arabic*]},leftmargin=*]
\item p.~53. ``every convex function'' now reads ``every continuous convex function''.
\item p.~53. The index range $0<\xi<\xi_0$ now includes $0$, since $U_0=\emptyset$ belongs to the family.
\item p.~54. Condition (v) now excludes $x=0$. There the limsup equals $2p_0(u)$, which is positive for $u\ne0$. A remark is added in the proof of $(2)\Rightarrow(1)$ (p.~55), the words ``for $x\ne0$'' are added before the Fatou estimate (p.~55), and a remark is added at the end of the proof (p.~62).
\item p.~55. ``$0\in\supp\phi$'' now reads ``$\phi(0)>0$'', which is what (iii) needs.
\item p.~55. The bounds on $p_0$ were interchanged.
\item pp.~58--59. $s_n$ is a supremum over the remainder set $R_n$, not over $V_n$. Changed in (ii) and in (b), with a sentence defining $R_n$.
\item p.~59. $p_0(x)$ now reads $p_0^2(x)$.
\item p.~61. A strict inequality now reads $\le$.
\item p.~61. A sentence showing $s_\infty>0$ is added; it is needed for the next step.
\item p.~61. The functionals must be divided by $s_\infty$ to lie in the subdifferential.
\item p.~62. $p_k^2$ now reads $p_0^2$, and the last term is evaluated at $\einf-\gamma_ke_k$ instead of $\einf$.
\item p.~62. $p_0^2$ in the two square brackets now reads $p_0$, as in the identity it comes from.
\end{enumerate}
Unmarked typing corrections: $\cU_n$ to $\cU^n$ (p.~58), a missing full stop after ``This establishes (c)'' (p.~61), and a repeated ``we'' (p.~62). The author's handwritten changes in the thesis are included as part of the original text.
\fi
\end{document}